\documentclass[preprint,11pt]{elsarticle}

\usepackage[margin=1in]{geometry}
\usepackage{amsmath,amssymb,amsthm}
\usepackage{enumitem}
\usepackage{tikz}
\usepackage{booktabs}
\usepackage{hyperref}
\hypersetup{colorlinks=true,linkcolor=blue!50!black,citecolor=blue!50!black,urlcolor=blue!50!black}

\numberwithin{equation}{section}
\newtheorem{theorem}[equation]{Theorem}
\newtheorem{proposition}[equation]{Proposition}
\newtheorem{lemma}[equation]{Lemma}
\newtheorem{corollary}[equation]{Corollary}
\newtheorem{definition}[equation]{Definition}
\newtheorem{remark}[equation]{Remark}
\newtheorem{example}[equation]{Example}
\newtheorem{conjecture}[equation]{Conjecture}

\newcommand{\MM}{\mathcal{M}}
\newcommand{\TT}{\mathcal{T}}
\newcommand{\HH}{\mathcal{H}}
\newcommand{\R}{\mathbb{R}}
\newcommand{\ZZ}{\mathbb{Z}}
\newcommand{\N}{\mathcal{N}}
\newcommand{\Aut}{\operatorname{Aut}}
\newcommand{\rank}{\operatorname{rank}}
\newcommand{\arccosh}{\operatorname{arccosh}}
\newcommand{\Pb}{\overline P}
\newcommand{\Po}{P^\circ}

\makeatletter
\def\ps@pprintTitle{%
  \let\@oddhead\@empty
  \let\@evenhead\@empty
  \def\@oddfoot{\reset@font\hfil\thepage\hfil}%
  \let\@evenfoot\@oddfoot}
\makeatother

\begin{document}

\begin{frontmatter}

\title{Hyperelliptic Loci in Higher Genus: A General Theory, the
Genus-Three Case, and Two Platonic Exceptions}

\author{Armando Rodado Amaris}
\ead{armando@rodadolab.com}
\affiliation{organization={Centre for Quantum Software and Information, University of Technology Sydney},
  city={Sydney},
  state={NSW},
  country={Australia}}

\begin{abstract}
The Weierstrass points of a hyperelliptic Riemann surface of genus
$g\ge2$ determine a Delaunay triangulation $T$ of the quotient sphere
with $2g+2$ vertices, and the possible angle data of $T$ form a
polytope $\Pb(T)$, the fractional perfect matching polytope of $T$,
whose interior is the corresponding cell of the hyperelliptic locus
when $T$ is realizable. We study these polytopes in every genus. A
triangulation with all vertex degrees equal exists only in genus $2$
and $5$: the octahedron and the icosahedron, with explicit
equilateral realizations of side $\arccosh(1+\sqrt2)$ and
$\arccosh(2+\sqrt5)$. The $2g$-gonal bipyramids are realizable in
every genus by isosceles triangles with sides $\arccosh\cot(\pi/4g)$
and base $\arccosh(1+2\cos(\pi/2g))$, and their polytopes have exactly
$g^2(g^2+5)/3$ vertices, which we count by type. In general, a vertex
of $\Pb(T)$ consists of a matching and disjoint odd cycles; we prove
that if $T$ is not realizable, every odd cycle avoids a Hall-tight
set, so no vertex is covered by odd cycles alone. For all $7844$
simple triangulations with $6$, $8$, $10$ or $12$ vertices the converse
holds:
$T$ is realizable if and only if every arithmetically possible
odd-cycle pattern occurs. We describe how vertices behave under
Whitehead moves, and study a reduction from genus $g$ to $g-1$ that
deletes two adjacent vertices of degree $4$; it commutes with flips
away from them, and its inverse preserves realizability. The finite
statements are verified in Lean~4.
\end{abstract}


\end{frontmatter}

\section{Introduction}\label{sec:intro}

A closed Riemann surface $X$ of genus $g\ge2$ is hyperelliptic if it
admits an involution $\tau$ with quotient the sphere. Its $2g+2$ fixed
points, the Weierstrass points, determine a canonical cell
decomposition of $X$, the Delaunay decomposition with respect to these
points~\cite{BowditchEpstein1988}, and this descends to the quotient
sphere $X/\tau$, which carries $2g+2$ cone points of angle $\pi$. For
$g=2$, where every surface is hyperelliptic, the author's
thesis~\cite{Thesis} and the papers~\cite{Paper1,Paper2} describe the
resulting cell decomposition of the moduli space $\MM_2$: the generic
decompositions are triangulations of the sphere with six vertices, of
twenty combinatorial types, and the surfaces with a given type form a
polytope of angle coordinates. The companion paper~\cite{Paper5}
extends the realizability theory to every genus: a triangulation $T$
with $2g+2$ vertices is the Delaunay triangulation of a hyperelliptic
surface if and only if its incidence system has a strictly positive
solution, which happens if and only if $T$ satisfies a strict Hall
condition on independent sets, and the surfaces realizing $T$ form an
open polytope of dimension $4g-2$.

This paper studies the closures of these polytopes in every genus.
With $x=\psi/\pi$, where $\psi$ are the angle coordinates
of~\cite{Paper5}, the closed polytope is
\[
\Pb(T)=\{x\in\R^{E(T)}_{\ge0} : A_Tx=\mathbf 1\},
\]
the fractional perfect matching polytope of $T$, and its vertices are
the spanning subgraphs of $T$ whose components are single edges and
odd cycles (Balinski's theorem; see~\cite[Theorem~7.1]{Paper2}). Our
results are the following.

\begin{itemize}[leftmargin=1.5em]
\item \emph{Two Platonic exceptions} (Section~\ref{sec:platonic}). A
triangulation in our class with all vertex degrees equal exists only
for $g=2$ and $g=5$. The octahedron and the icosahedron are realized
by equilateral triangles with $\cosh\ell=1+\sqrt2$ and
$\cosh\ell=2+\sqrt5$ (Theorem~\ref{thm:platonic},
Proposition~\ref{prop:equilateral}).
\item \emph{Bipyramids} (Section~\ref{sec:bipyramid}). The
$2g$-gonal bipyramid is realized, for every $g$, by isosceles
triangles with legs $\arccosh\cot(\pi/4g)$ and base
$\arccosh(1+2\cos(\pi/2g))$; this is the Delaunay triangulation of the
point of~\cite[Corollary~5.10]{Paper5} (Theorem~\ref{thm:closedform}).
Its polytope has $g^2(g^2+5)/3$ vertices: $2g^2$ perfect matchings and,
for each even $h$ with $6\le h\le2g+2$, $g(h-4)(g+2-h/2)$ vertices
with two odd cycles covering $h$ vertices
(Theorem~\ref{thm:bipyramidvertices}).
\item \emph{Odd cycles and realizability} (Section~\ref{sec:oddcycles}).
If $T$ is not realizable but $\Pb(T)\ne\emptyset$, there is an
independent set $I$ with $|\N(I)|=|I|$, and no odd cycle of any vertex
meets $I\cup\N(I)$ (Proposition~\ref{prop:tight}). Hence a vertex
covered entirely by odd cycles forces realizability. For all simple
triangulations with at most $12$ vertices, $T$ is realizable if and
only if every value $h\in\{0,6,8,\dots,2g+2\}$ of the number of
vertices covered by odd cycles occurs (Theorem~\ref{thm:census}); we
conjecture this in every genus.
\item \emph{The genus-three case} (Section~\ref{sec:genus3}): the
fourteen simple triangulations with eight vertices, their symmetries
and their vertex patterns, and the hexagonal bipyramid, dual to the
hexagonal prism, with $\cosh\ell_1=2+\sqrt3$ and
$\cosh\ell_2=1+\sqrt3$.
\item \emph{Whitehead moves} (Section~\ref{sec:whitehead}). The
vertices of the polytopes of two triangulations related by a flip are
those of the common face plus those using the new edge; for a rim
flip of the bipyramid there is exactly one new vertex
(Theorem~\ref{thm:rimflip}).
\item \emph{Genus reduction} (Section~\ref{sec:reduction}). Deleting
two adjacent vertices of degree $4$ and closing the hole gives a
triangulation of genus $g-1$; it takes the $2g$-gonal bipyramid to the
$(2g-2)$-gonal one, corresponds dually to gluing two squares of the
prism, carries the vertices with the deleted edge matched bijectively
onto a face, commutes with every flip away from the two vertices, and
its inverse preserves realizability (Theorem~\ref{thm:lift}).
\end{itemize}

Every computational statement is checked by an independent script
(Section~\ref{sec:verify}), and the finite instances, together with
the divisibility argument and the exact algebraic identities, are
verified in Lean~4 (Section~\ref{sec:lean}).

\section{Setting}\label{sec:setting}

\subsection{Triangulations}

All graphs may have loops and multiple edges; a loop counts twice in
the degree of its vertex. We use the terminology of~\cite{Paper5}. For
$g\ge1$, $C_g$ is the set of connected trivalent graphs embedded in the
sphere, without loops, with $2g+2$ faces, up to orientation-preserving
homeomorphism~\cite[Definition~2.1]{Paper5}. For $G\in C_g$ the dual
$T=T_G$ is a triangulation of the sphere~\cite[Definition~2.2]{Paper5}.

\begin{definition}\label{def:class}
We write $\TT_g$ for the set of triangulations $T_G$, $G\in C_g$.
Equivalently, $T\in\TT_g$ is a triangulation of the sphere, possibly
with loops and multiple edges, with $2g+2$ vertices, in which every
edge borders two distinct triangles and no vertex has degree $1$. We
call $T$ \emph{simple} if it has neither loops nor multiple edges.
\end{definition}

\begin{proposition}\label{prop:counts}
A graph $G\in C_g$ has $4g$ vertices, $6g$ edges and $2g+2$ faces, and
$T\in\TT_g$ has $2g+2$ vertices, $6g$ edges and $4g$ triangles.
\end{proposition}
\begin{proof}
Euler's formula $V-E+F=2$ and $3V=2E$ give $V=2(F-2)$ and
$E=3(F-2)$; put $F=2g+2$. Duality exchanges vertices and faces.
\end{proof}

A simple triangulation of the sphere with at least four vertices is
$3$-connected, its dual is trivalent and loopless, so simple
triangulations with $2g+2$ vertices belong to $\TT_g$. The numbers of
simple triangulations with $6,8,10,12$ vertices, up to isomorphism,
are $2,14,233,7595$~\cite{BowenFisk1967}.

\subsection{Hyperelliptic surfaces and realizations}

Let $X$ be a hyperelliptic surface of genus $g$ with its hyperbolic
metric, $\tau$ its hyperelliptic involution and $W$ its $2g+2$
Weierstrass points. The Delaunay decomposition $D_X$ of $X$ with
respect to $W$ is $\tau$-invariant, and $D_X/\tau$ is a cell
decomposition of the sphere $O=X/\tau$ with vertex set the images of
$W$, the cone points of angle $\pi$~\cite[Section~5.1]{Paper5}. A
\emph{realization} of $T\in\TT_g$ is a hyperelliptic surface $X$
together with a homeomorphism $O\to S^2$ carrying $D_X/\tau$ onto
$T$~\cite[Definition~5.1]{Paper5}, and $T$ is \emph{realizable} if it
has one. Generically $D_X/\tau$ is a triangulation in $\TT_g$.

\subsection{The polytopes}

Let $A_T$ be the vertex--edge incidence matrix of $T$, a loop
contributing $2$.

\begin{definition}\label{def:polytope}
For $T\in\TT_g$ let
\[
\Pb(T)=\{x\in\R^{E(T)}:x\ge0,\ A_Tx=\mathbf1\},\qquad
\Po(T)=\{x\in\Pb(T):x>0\}.
\]
A point of $\Pb(T)$ is a \emph{fractional perfect matching} of $T$.
\end{definition}

The variables are $x_e=\psi_e/\pi$, where $\psi_e=\pi-\theta^*_e$ and
$\theta^*_e$ is the exterior intersection angle of the circumcircles
of the two triangles at $e$~\cite[Definition~2.4]{Paper5}; geometrically,
$\pi x_e$ is the angle subtended at an endpoint of $e$ by the dual
Voronoi edge~\cite[Definition~2.1]{Paper2}, and the equation of a
vertex says that these angles fill its cone angle $\pi$.

\begin{theorem}[\cite{Paper5}]\label{thm:paper5}
Let $T\in\TT_g$, $g\ge2$. The following are equivalent:
\begin{enumerate}[label=(\alph*)]
\item $T$ is realizable;
\item $\Po(T)\ne\emptyset$;
\item $|\N(I)|>|I|$ for every nonempty independent set $I$ of vertices
of $T$ (the strict Hall condition).
\end{enumerate}
Marked realizations of $T$ correspond bijectively to the points of
$\Po(T)$, and realizations up to isometry to $\Po(T)$ modulo $\Aut^+(T)$.
\end{theorem}
\begin{proof}
This is~\cite[Theorem~5.9]{Paper5}, which uses the independence of the
face inequalities~\cite[Theorem~3.3]{Paper5}, and~\cite[Theorem~6.2]{Paper5};
$T$ is connected and not bipartite, since it has triangles.
\end{proof}

\begin{proposition}\label{prop:dim}
Let $T\in\TT_g$. Then $\rank A_T=2g+2$, the affine space
$\{A_Tx=\mathbf1\}$ has dimension $4g-2$, and $\dim\Pb(T)=4g-2$ if
and only if $T$ is realizable. In that case $\Pb(T)$ is the closure of
$\Po(T)$.
\end{proposition}
\begin{proof}
$T$ is connected and contains a triangle, so $\rank A_T=2g+2$ by the
rank lemma~\cite[Lemma~5.8]{Paper5}, and the affine space has
dimension $6g-(2g+2)=4g-2$. No coordinate $x_e$ is constant on it:
otherwise there is $y$ with $y_u+y_v=0$ on every edge $uv\ne e$ (and
$y_u=0$ at loops), which forces $T-e$ to be bipartite, while $T-e$
still contains a triangle, because $T$ has $4g\ge8$ triangles and $e$
lies on two. If $\Po(T)\ne\emptyset$, it is a nonempty relatively
open subset of the affine space, so it has dimension $4g-2$ and is
dense in the convex set $\Pb(T)$. Conversely, if $\dim\Pb(T)=4g-2$, a
relative interior point $x$ of $\Pb(T)$ is interior in the affine
space; if $x_e=0$ for some $e$, moving within the affine space in a
direction that decreases $x_e$ would leave $\Pb(T)$, so $x>0$.
\end{proof}

So for realizable $T$ the polytope $\Pb(T)$ is the closure of the cell
of the hyperelliptic locus $\HH_g$ of type $T$, which has real
dimension $4g-2=\dim_\R\HH_g$, while for $g\ge3$ the moduli space
$\MM_g$ has the larger dimension $6g-6$. On the boundary, $x_e=0$
means that the four vertices around $e$ are concyclic, and $x_e=1$
means that a single wedge fills the whole cone angle at an endpoint
of $e$~\cite[Section~11.2]{Paper2}.

\section{Uniform triangulations: two Platonic exceptions}\label{sec:platonic}

\begin{theorem}\label{thm:platonic}
Let $g\ge2$. If $T\in\TT_g$ has all its vertex degrees equal, then
$g=2$ and every degree is $4$, or $g=5$ and every degree is $5$. For
$g=2$ the only such $T$ is the octahedron; for $g=5$ the icosahedron is
the only simple one. Both are realizable, and their duals are the cube
and the dodecahedron.
\end{theorem}
\begin{proof}
The common degree is $d=2|E(T)|/|V(T)|=12g/(2g+2)=6g/(g+1)$, so
$(g+1)\mid 6g$. Since $6g=6(g+1)-6$, this means $(g+1)\mid6$, so
$g\in\{0,1,2,5\}$, and $g\ge2$ leaves $g=2$, $d=4$ and $g=5$, $d=5$.
Among the twenty triangulations of $\TT_2$ only the octahedron is
$4$-regular~\cite[Tables~1--2]{Paper2}, and among the $7595$ simple
triangulations with $12$ vertices only the icosahedron is
$5$-regular (Section~\ref{sec:verify}). A $d$-regular graph has the
positive fractional perfect matching $x\equiv1/d$, so both are
realizable by Theorem~\ref{thm:paper5}.
\end{proof}

To write down the realizations we use the following converse of the
construction in~\cite[Theorem~5.9]{Paper5}.

\begin{lemma}\label{lem:triangles}
Let $O$ be a sphere obtained by gluing hyperbolic triangles along the
pattern of $T\in\TT_g$, such that the total angle at every vertex is
$\pi$, and suppose that the circumcentre $c_f$ of every triangle $f$
exists and lies in its interior. For an edge $e$ of $f$ let $u_{e,f}$
be the base angle of the isosceles triangle with apex $c_f$ and base
$e$, and put $\psi_e=u_{e,f}+u_{e,f'}$, where $f,f'$ are the triangles
at $e$. Then $\psi/\pi\in\Po(T)$, the hyperelliptic double cover of
$O$ branched at the vertices realizes $T$, and it is the realization
corresponding to $\psi/\pi$ in Theorem~\ref{thm:paper5}.
\end{lemma}
\begin{proof}
Cut each triangle $f$ from $c_f$ into three isosceles triangles. For
an edge $e=ww'$ between $f$ and $f'$, the two isosceles triangles on
$e$ form the quadrilateral $w\,c_f\,w'\,c_{f'}$ with $|wc_f|=|w'c_f|$
and $|wc_{f'}|=|w'c_{f'}|$; it is symmetric in the line $c_fc_{f'}$,
so it is a kite in the sense of~\cite[Definition~5.2]{Paper5}, with
angle $\psi_e$ at $w$, and $0<\psi_e<\pi$ since the $u$ are positive
and $u_{e,f}$ is less than the angle of $f$ at $w$. The total angle at
$c_f$ is $2\pi$. So the circumcircles form a hyperbolic circle pattern
of type $T$ with intersection angles $\pi-\psi$ and $\Phi\equiv2\pi$,
and the cone angle at a vertex, which is $\pi$ by hypothesis, is the
sum of the $\psi_e$ over its edge-ends; thus $\psi/\pi$ satisfies
$A_T(\psi/\pi)=\mathbf1$ and is positive. The proof of
(b)$\Rightarrow$(a) in~\cite[Theorem~5.9]{Paper5} shows that for such
a pattern the lifted decomposition of the double cover is its
Delaunay decomposition, and the uniqueness in Springborn's
theorem~\cite[Theorem~5.3]{Paper5} identifies it with the realization
of $\psi/\pi$.
\end{proof}

When the circumcentre is interior, the angles of $f$ at the ends of
$e$ are $u_{e,f}+u_{e',f}$ and $u_{e,f}+u_{e'',f}$, so
$u_{e,f}=\tfrac12(\beta+\gamma-\alpha)$, where $\beta,\gamma$ are the
angles of $f$ at the ends of $e$ and $\alpha$ is the opposite angle.

\begin{proposition}\label{prop:equilateral}
For $d=4,5$, gluing equilateral hyperbolic triangles with angles
$\pi/d$ along the octahedron, resp.\ the icosahedron, gives the
realization corresponding to the uniform point $x\equiv1/d$. The side
is
\[
\cosh\ell=\frac{\cos(\pi/d)}{1-\cos(\pi/d)}=
\begin{cases}1+\sqrt2, & d=4\ (\ell\approx1.5286),\\
2+\sqrt5, & d=5\ (\ell\approx2.1226).\end{cases}
\]
\end{proposition}
\begin{proof}
An equilateral triangle with angle $\alpha=\pi/d<\pi/3$ exists, its
centre is equidistant from the vertices and interior, and
$u_{e,f}=\alpha/2$ for every side, so $\psi_e=\alpha=\pi/d$ and the
angle at each vertex is $d\alpha=\pi$. Lemma~\ref{lem:triangles}
applies. The law of cosines for angles,
$\cosh c=(\cos\gamma+\cos\alpha\cos\beta)/(\sin\alpha\sin\beta)$,
gives $\cosh\ell=\cos\alpha(1+\cos\alpha)/\sin^2\alpha
=\cos\alpha/(1-\cos\alpha)$. With $\cos(\pi/4)=\sqrt2/2$ and
$\cos(\pi/5)=(1+\sqrt5)/4$ this is $1+\sqrt2$ and $2+\sqrt5$.
\end{proof}

For $d=4$ this is the point found in~\cite[Proposition~7.2]{Paper1}.
For every other genus no triangulation is vertex-transitive in this
sense, and the most symmetric candidates have two vertex orbits, like
the bipyramids of the next section.

\section{Bipyramids}\label{sec:bipyramid}

\begin{definition}\label{def:bipyramid}
For $g\ge2$, the \emph{$2g$-gonal bipyramid} $T_g$ has \emph{rim}
vertices $r_0,\dots,r_{2g-1}$ forming a cycle (indices mod $2g$) and
two \emph{hubs} $H_1,H_2$, each joined to every rim vertex; its
triangles are $H_kr_ir_{i+1}$. It lies in $\TT_g$, its hubs have
degree $2g$ and its rim vertices degree $4$, and its dual is the
$2g$-gonal prism $P_g$ of~\cite[Section~2.3]{Paper5}: the hubs are dual
to the two $2g$-gons and the rim vertices to the squares. $T_2$ is the
octahedron.
\end{definition}

By~\cite[Corollary~5.10]{Paper5}, $T_g$ is realizable, with
$\psi=\pi/(2g)$ on the hub--rim edges (dual to the edges of the two
$2g$-cycles of the prism) and $\psi=\pi/2-\pi/(2g)$ on the rim edges
(dual to the rungs).

\begin{theorem}\label{thm:closedform}
Let $g\ge2$ and $\alpha=\pi/(2g)$. Gluing $4g$ copies of the isosceles
hyperbolic triangle with apex angle $\alpha$ and base angles $\pi/4$,
apex at a hub, gives the realization of $T_g$ corresponding to the
point of~\cite[Corollary~5.10]{Paper5}. Its hub--rim edges have length
$\ell_1$ and its rim edges length $\ell_2$, where
\[
\cosh\ell_1=\cot\frac{\pi}{4g},\qquad
\cosh\ell_2=1+2\cos\frac{\pi}{2g}.
\]
For $g=3$: $\cosh\ell_1=2+\sqrt3$, $\cosh\ell_2=1+\sqrt3$
($\ell_1\approx1.9917$, $\ell_2\approx1.6629$).
\end{theorem}
\begin{proof}
Since $\alpha+2\cdot\pi/4<\pi$, the triangle exists. The total angle is
$2g\alpha=\pi$ at a hub and $4\cdot\pi/4=\pi$ at a rim vertex. By the
law of cosines for angles, the leg opposite a base angle has
$\cosh\ell_1=(\cos\tfrac\pi4+\cos\alpha\cos\tfrac\pi4)/(\sin\alpha\sin\tfrac\pi4)
=(1+\cos\alpha)/\sin\alpha=\cot(\alpha/2)$, and the base has
$\cosh\ell_2=(\cos\alpha+\cos^2\tfrac\pi4)/\sin^2\tfrac\pi4=1+2\cos\alpha$.

The circumcentre lies on the axis of symmetry. Let $M$ be the midpoint
of the base and $m$ the height, so $\cosh m=\cosh\ell_1/\cosh(\ell_2/2)$.
Along the axis from the apex to $M$, the difference between the
distances to the apex and to a base vertex goes from $-\ell_1<0$ to
$m-\ell_2/2$, which is positive because
$\cosh\ell_1=(1+\cos\alpha)/\sin\alpha>1+\cos\alpha=\cosh^2(\ell_2/2)$.
So the circumcentre exists and lies in the interior. By the remark
after Lemma~\ref{lem:triangles}, $u=\alpha/2$ on the legs and
$u=\pi/4-\alpha/2$ on the base, so $\psi=\alpha=\pi/(2g)$ on the
hub--rim edges and $\psi=\pi/2-\pi/(2g)$ on the rim edges. These are
the values of~\cite[Corollary~5.10]{Paper5}, and
Lemma~\ref{lem:triangles} applies. For $g=3$,
$\cot(\pi/12)=2+\sqrt3$ and $1+2\cos(\pi/6)=1+\sqrt3$.
\end{proof}

As a check, the area is $4g(\pi-\alpha-\pi/2)=2\pi(g-1)$, the area of a
sphere with $2g+2$ cone points of angle $\pi$, that is, half the area
$4\pi(g-1)$ of $X$. For $g=2$ both lengths are $\arccosh(1+\sqrt2)$,
the octahedral point of Proposition~\ref{prop:equilateral}; as
$g\to\infty$, $\ell_2\to\arccosh3$ and $\ell_1\to\infty$.

The vertices of $\Pb(T)$ for any graph are described by Balinski's
theorem, which we state in the form proved
in~\cite[Theorem~7.1 and Corollary~7.2]{Paper2} (the proof there is for
any graph with loops).

\begin{theorem}[\cite{Balinski1965,Paper2}]\label{thm:balinski}
For any graph $\Gamma$, the vertices of
$\{x\ge0:A_\Gamma x=\mathbf1\}$ correspond bijectively to the spanning
subgraphs of $\Gamma$ each of whose components is a single non-loop
edge, a loop, or an odd cycle of length at least $3$: the vertex is
$1$ on the single edges, $\tfrac12$ on the edges of the other
components, and $0$ elsewhere.
\end{theorem}

For a vertex of $\Pb(T)$, $T\in\TT_g$, write $m$ for the number of
single edges, $c$ for the number of other (\emph{odd}) components and
$h$ for the number of vertices they cover, so $2m+h=2g+2$. Each odd
component covers an odd number of vertices, so $c$ is even. If $T$
has no loops, every odd component is a cycle of length at least $3$,
so $h=0$ or $6\le h\le2g+2$ with $h$ even, and $c\le(2g+2)/3$.

\begin{theorem}\label{thm:bipyramidvertices}
Let $g\ge2$. Every vertex of $\Pb(T_g)$ is either a perfect matching
($c=0$) or has exactly two odd cycles, one through each hub, with the
other vertices matched by rim edges. There are $2g^2$ perfect
matchings, and for each even $h$ with $6\le h\le2g+2$ there are
\[
g\,(h-4)\,\bigl(g+2-\tfrac h2\bigr)
\]
vertices with $c=2$ covering $h$ vertices. In total $\Pb(T_g)$ has
$g^2(g^2+5)/3$ vertices. In particular every value of $h$ allowed for
loopless triangulations occurs.
\end{theorem}
\begin{proof}
The rim cycle has even length, so every odd cycle of $T_g$ passes
through a hub; a cycle through both hubs would leave no hub for a
second odd cycle, and $c$ is even, so $c\in\{0,2\}$, and when $c=2$
each cycle passes through exactly one hub. A cycle through $H_k$ and no
other hub is $H_k$ followed by an arc of $a_k$ consecutive rim vertices,
of length $a_k+1$, so $a_k\ge2$ is even.

\emph{Perfect matchings.} The hubs are not adjacent, so $H_1,H_2$ are
matched to distinct rim vertices $s,t$; the rest of the rim is two arcs
(one possibly empty), each matched in its unique way, which requires
both arcs to be even, that is, $t-s$ odd. There are $2g$ choices of
$s$ and $g$ of $t$, so $2g^2$ perfect matchings.

\emph{Two cycles.} Choose the arc $A_1$ of $H_1$ ($2g$ starting
points, length $a_1$), then a gap of even length $b\ge0$, then the arc
$A_2$ of $H_2$ (length $a_2$); the remaining gap has length
$2g-a_1-a_2-b$, also even, and the two gaps are matched uniquely. With
$a_1+a_2=h-2$, there are $(h-4)/2$ choices of $(a_1,a_2)$ and
$g+2-h/2$ of $b$, so $2g\cdot\frac{h-4}2\cdot(g+2-\frac h2)$
vertices. Summing, with $h=2t+4$,
\[
2g^2+\sum_{t=1}^{g-1}2g\,t\,(g-t)=2g^2+\frac{g^2(g^2-1)}3
=\frac{g^2(g^2+5)}3 .\qedhere
\]
\end{proof}

\begin{table}[htbp]
\centering\footnotesize
\begin{tabular}{@{}c r l@{}}
\toprule
$g$ & $|V(\Pb(T_g))|$ & counts by $(m,c,h)$\\
\midrule
$2$ & $12$ & $(3,0,0){:}\,8$, $(0,2,6){:}\,4$\\
$3$ & $42$ & $(4,0,0){:}\,18$, $(1,2,6){:}\,12$, $(0,2,8){:}\,12$\\
$4$ & $112$ & $(5,0,0){:}\,32$, $(2,2,6){:}\,24$, $(1,2,8){:}\,32$, $(0,2,10){:}\,24$\\
$5$ & $250$ & $(6,0,0){:}\,50$, $(3,2,6){:}\,40$, $(2,2,8){:}\,60$, $(1,2,10){:}\,60$, $(0,2,12){:}\,40$\\
$6$ & $492$ & $(7,0,0){:}\,72$, $(4,2,6){:}\,60$, $(3,2,8){:}\,96$, $(2,2,10){:}\,108$, $(1,2,12){:}\,96$, $(0,2,14){:}\,60$\\
$7$ & $882$ & $(8,0,0){:}\,98$, $(5,2,6){:}\,84$, $(4,2,8){:}\,140$, $(3,2,10){:}\,168$, $(2,2,12){:}\,168$, $(1,2,14){:}\,140$, $(0,2,16){:}\,84$\\
\bottomrule
\end{tabular}
\caption{Vertices of $\Pb(T_g)$ for the $2g$-gonal bipyramid
(Theorem~\ref{thm:bipyramidvertices}); the counts were also obtained
by direct enumeration, for $g\le8$. For $g=2$ these are the eight
perfect matchings and four pairs of opposite triangles of the
octahedron~\cite{Paper2}.}
\label{tab:bipyramid}
\end{table}

\section{Odd cycles and realizability}\label{sec:oddcycles}

Theorem~\ref{thm:bipyramidvertices} shows that for the bipyramids
every arithmetically possible value of $h$ occurs. This fails for some
triangulations, and the next proposition explains why.

\begin{proposition}\label{prop:tight}
Let $\Gamma$ be a graph, $x$ a fractional perfect matching of
$\Gamma$, and $I$ an independent set with $|\N(I)|=|I|$. Then $x_e=0$
for every edge $e$ with an end in $\N(I)$ and no end in $I$.
Consequently no odd component of a vertex of
$\{x\ge0:A_\Gamma x=\mathbf1\}$ meets $I\cup\N(I)$.
\end{proposition}
\begin{proof}
Every edge meeting $I$ has exactly one end in $I$ and the other in
$\N(I)$, since $I$ is independent (and so has no loops). Summing the
equations over $I$ gives $|I|=\sum_{e\text{ meets }I}x_e$; summing
over $\N(I)$ gives $|\N(I)|=\sum_{e\text{ meets }I}x_e+R$, where $R\ge0$
is the sum of $x_e$ over the ends in $\N(I)$ of the edges not meeting
$I$. Hence $R=0$, which is the first claim. Let $C$ be an odd
component of a vertex, so $x=\tfrac12$ on its edges. A loop at a vertex
of $\N(I)$ would contribute to $R$, and a loop at a vertex of $I$
contradicts independence. If a cycle $C$ passes through $w\in\N(I)$,
both of its edges at $w$ meet $I$, so both neighbours of $w$ on $C$ lie
in $I$; and both neighbours on $C$ of a vertex of $I$ lie in $\N(I)$.
Hence, if $C$ meets $I\cup\N(I)$, its vertices alternate between $I$
and $\N(I)$, and $C$ has even length, a contradiction.
\end{proof}

\begin{corollary}\label{cor:tight}
Let $T\in\TT_g$ be not realizable, with $\Pb(T)\ne\emptyset$. Then
there is a nonempty independent set $I$ with $|\N(I)|=|I|$, and every
vertex of $\Pb(T)$ has $h\le2g+2-2|I|$; in particular no vertex has
$h=2g+2$. If moreover $I\cup\N(I)=V(T)$, then every vertex of
$\Pb(T)$ is a perfect matching, and $\Pb(T)$ is the perfect matching
polytope of the bipartite graph of edges between $I$ and $\N(I)$.
\end{corollary}
\begin{proof}
By Theorem~\ref{thm:paper5} some nonempty independent $I$ has
$|\N(I)|\le|I|$; summing the equations of a point of $\Pb(T)$ as in the
proof above gives $|\N(I)|\ge|I|$. Apply
Proposition~\ref{prop:tight}. If $I\cup\N(I)=V(T)$, every vertex has
$h=0$, and by Proposition~\ref{prop:tight} it is supported on the
edges between $I$ and $\N(I)$, so $\Pb(T)$ is the fractional perfect
matching polytope of that bipartite graph, which is the perfect
matching polytope (Birkhoff--von Neumann).
\end{proof}

\begin{example}[the triakis tetrahedron]\label{ex:triakis}
Stack a vertex on each face of a tetrahedron: $T_0$ has the four
original vertices $\{0,1,2,3\}$, of degree $6$, and four stacked
vertices $I=\{4,5,6,7\}$, of degree $3$. It is a simple triangulation
in $\TT_3$. $I$ is independent with $\N(I)=\{0,1,2,3\}$, so $T_0$ is
not realizable, and $I\cup\N(I)=V(T_0)$; by
Corollary~\ref{cor:tight}, $\Pb(T_0)$ consists of perfect matchings
only. There are exactly nine.
\end{example}

\begin{example}\label{ex:stacked4}
Let $N,S$ be opposite vertices of the octahedron and $2,3,4,5$ its
equator, and stack a vertex on each of the four faces at $N$. The set
$I$ of the four stacked vertices together with $S$ is independent, and
$\N(I)=\{N,2,3,4,5\}$, so this triangulation of $\TT_4$ is not
realizable and $\Pb$ has only perfect matchings (sixteen). Stacking
instead on four faces that meet every octahedral vertex twice,
$N23$, $N45$, $S34$, $S52$, gives a realizable triangulation, and
every $h\in\{0,6,8,10\}$ occurs.
\end{example}

For simple triangulations of small genus the converse of
Corollary~\ref{cor:tight} holds.

\begin{theorem}[computational]\label{thm:census}
Let $T$ be a simple triangulation of the sphere with $2g+2$ vertices,
$2\le g\le5$. Then:
\begin{enumerate}[label=(\roman*)]
\item the following are equivalent: $T$ is realizable; some vertex of
$\Pb(T)$ has $h=2g+2$; every $h\in\{0,6,8,\dots,2g+2\}$ occurs at some
vertex of $\Pb(T)$;
\item if $T$ is not realizable, every vertex of $\Pb(T)$ is a perfect
matching;
\item $T$ has a perfect matching.
\end{enumerate}
The numbers of triangulations up to isomorphism are:
\begin{center}
\begin{tabular}{@{}lrrrr@{}}
\toprule
$g$ & 2 & 3 & 4 & 5\\
\midrule
simple triangulations & $2$ & $14$ & $233$ & $7595$\\
realizable & $2$ & $13$ & $230$ & $7550$\\
not realizable & $0$ & $1$ & $3$ & $45$\\
\bottomrule
\end{tabular}
\end{center}
\end{theorem}
\begin{proof}
That $h=2g+2$ implies realizability holds in every genus, by
Corollary~\ref{cor:tight}. The rest is a computation over all simple
triangulations (Section~\ref{sec:verify}): realizability by the strict
Hall condition, and the vertices by Theorem~\ref{thm:balinski}. For
$g=3,4$ it is also verified in Lean (Section~\ref{sec:lean}).
\end{proof}

\begin{conjecture}\label{conj:full}
For every $g\ge2$ and every simple realizable $T\in\TT_g$, every
$h\in\{0,6,8,\dots,2g+2\}$ occurs at a vertex of $\Pb(T)$. In
particular, a simple triangulation would be realizable if and only if
it has a spanning subgraph all of whose components are odd cycles; the
``if'' direction holds by Corollary~\ref{cor:tight}.
\end{conjecture}

\begin{remark}[simplicity is needed]\label{rem:multi}
Among the $862$ triangulations of $\TT_3$~\cite[Section~10]{Paper5},
of which $451$ are realizable, there are $24$ realizable loopless ones
with multiple edges for which $h=8$ does not occur, and $13$ realizable
ones with loops for which $h=2$ (two loops) does not occur although
two disjoint loops exist. On the other hand, every realizable
triangulation among the $882$ of $\TT_2\cup\TT_3$ has a perfect
matching, as in Theorem~\ref{thm:census}(iii). Whether a realizable
$T\in\TT_g$ always has a perfect matching is open.
\end{remark}

The condition in Conjecture~\ref{conj:full} is existential, and its
two ingredients are classical.

\begin{proposition}\label{prop:exact}
Let $T\in\TT_g$ and $h\ge0$. Some vertex of $\Pb(T)$ has odd components
covering exactly $h$ vertices if and only if there is a set
$W\subseteq V(T)$ with $|W|=h$ such that the induced subgraph $T[W]$
has a spanning subgraph whose components are loops and odd cycles, and
$T-W$ satisfies Tutte's condition: $T-W-S$ has at most $|S|$ odd
components for every $S\subseteq V(T)\setminus W$.
\end{proposition}
\begin{proof}
By Theorem~\ref{thm:balinski} such a vertex is a choice of $W$, the
odd components on $W$, and a perfect matching of $T-W$, which exists
if and only if Tutte's condition holds~\cite{Tutte1947}.
\end{proof}

The existence of a spanning subgraph with all components odd cycles is
not covered by the classical factor theorems: Tutte's perfect
$2$-matching theorem and the $[1,2]$-factor theorem of Las
Vergnas~\cite{LasVergnas1978} allow even cycles or single edges.
Conjecture~\ref{conj:full} would say that for simple triangulations
the strict Hall condition is the right condition.

Finally, the number $c$ of odd cycles. For a simple triangulation,
$c\le\lfloor(2g+2)/3\rfloor$ and $c$ is even, so $c\le2$ for $g\le4$.
For $g=5$, $c=4$ requires four disjoint triangles covering all twelve
vertices.

\begin{proposition}[computational]\label{prop:cycles}
Among the $7550$ realizable simple triangulations with $12$ vertices,
$5127$ have a vertex of $\Pb(T)$ with four odd cycles and $2423$ do
not. The icosahedron has $2265$ vertices, ten of which are partitions
of its vertices into four faces.
\end{proposition}

\section{The genus-three case}\label{sec:genus3}

By~\cite[Section~10]{Paper5}, $\TT_3$ has $862$ elements up to
orientation-preserving homeomorphism, of which $451$ are realizable.
The simple ones are the $14$ triangulations with eight vertices, $17$
up to orientation-preserving homeomorphism, since three are chiral.
Table~\ref{tab:genus3} lists them; $|\Aut|$ counts all automorphisms
and $|\Aut^+|$ the orientation-preserving ones, which act on the
realizations (Theorem~\ref{thm:paper5}).

\begin{table}[htbp]
\centering\small
\begin{tabular}{@{}lccccrrrr@{}}
\toprule
degrees & $|\Aut^+|$ & $|\Aut|$ & chiral & realizable & $|V(\Pb)|$ & $h=0$ & $h=6$ & $h=8$\\
\midrule
$66444444$ & $12$ & $24$ & & yes & $42$ & $18$ & $12$ & $12$\\
$66663333$ & $12$ & $24$ & & no & $9$ & $9$ & $0$ & $0$\\
$55555533$ & $6$ & $12$ & & yes & $42$ & $18$ & $12$ & $12$\\
$55554444$ & $4$ & $8$ & & yes & $59$ & $19$ & $16$ & $24$\\
$77444433$ & $2$ & $4$ & & yes & $23$ & $13$ & $6$ & $4$\\
$66554433$ & $2$ & $4$ & & yes & $30$ & $14$ & $8$ & $8$\\
$65555433$ & $2$ & $4$ & & yes & $36$ & $16$ & $10$ & $10$\\
$66554433$ & $2$ & $2$ & yes & yes & $46$ & $16$ & $14$ & $16$\\
$75554433$ & $1$ & $2$ & & yes & $42$ & $15$ & $13$ & $14$\\
$66654333$ & $1$ & $2$ & & yes & $27$ & $13$ & $8$ & $6$\\
$66544443$ & $1$ & $2$ & & yes & $49$ & $16$ & $15$ & $18$\\
$65554443$ & $1$ & $2$ & & yes & $43$ & $17$ & $12$ & $14$\\
$76554333$ & $1$ & $1$ & yes & yes & $25$ & $12$ & $7$ & $6$\\
$76544433$ & $1$ & $1$ & yes & yes & $34$ & $14$ & $10$ & $10$\\
\bottomrule
\end{tabular}
\caption{The fourteen simple triangulations with eight vertices: degree
sequence, automorphism groups, realizability, and the number of
vertices of $\Pb(T)$ with $h=0$ ($m=4$), $h=6$ ($m=1$, two triangles)
and $h=8$ ($m=0$, a triangle and a pentagon).}
\label{tab:genus3}
\end{table}

The two most symmetric ones, with $|\Aut|=24$, behave oppositely. The
hexagonal bipyramid $T_3$, dual to the hexagonal prism, is realizable,
with the explicit realization $\cosh\ell_1=2+\sqrt3$,
$\cosh\ell_2=1+\sqrt3$ of Theorem~\ref{thm:closedform} and the $42$
vertices of Theorem~\ref{thm:bipyramidvertices}. The triakis
tetrahedron is not realizable (Example~\ref{ex:triakis}). So symmetry
alone does not predict realizability or the vertex structure; the
Hall condition does. The following table compares the most symmetric
realizable triangulations in genus $2$ and $3$.

\begin{center}
\small
\begin{tabular}{@{}lll@{}}
\toprule
& $g=2$: octahedron & $g=3$: hexagonal bipyramid\\
\midrule
$(V,E,F)$ of $T$ & $(6,12,8)$ & $(8,18,12)$\\
$\dim\Pb(T)$ & $6$ & $10$\\
degrees & $444444$ & $66444444$\\
$|\Aut^+(T)|$, $|\Aut(T)|$ & $24$, $48$ & $12$, $24$\\
$|V(\Pb(T))|$ & $12$ & $42$\\
$(m,h)$ of the vertices & $(3,0)$, $(0,6)$ & $(4,0)$, $(1,6)$, $(0,8)$\\
symmetric realization & $\cosh\ell=1+\sqrt2$ & $\cosh\ell_1=2+\sqrt3$, $\cosh\ell_2=1+\sqrt3$\\
\bottomrule
\end{tabular}
\end{center}

\section{Whitehead moves}\label{sec:whitehead}

Let $e$ be an edge of $T\in\TT_g$ with triangles $uvw$ and $vux$. The
\emph{flip} at $e$ replaces $e$ by the edge $e'=wx$; it is dual to a
Whitehead move of $G=T^*$~\cite{Paper1}. We consider flips whose result
$T'$ is again in $\TT_g$, and identify the edges of $T-e=T'-e'$.

\begin{lemma}\label{lem:flipface}
$\Pb(T)\cap\{x_e=0\}$ and $\Pb(T')\cap\{x_{e'}=0\}$ are both equal to
$\Pb(T-e)$. Hence the vertices of $\Pb(T')$ are the vertices of
$\Pb(T-e)$ together with those that use $e'$, that is, have
$x_{e'}>0$.
\end{lemma}
\begin{proof}
Both sets consist of the fractional perfect matchings of $T-e$. A face
of a polytope has as vertices exactly the vertices of the polytope
lying in it.
\end{proof}

For $g=2$ this is the gluing of~\cite[Theorem~8.4]{Paper2}. On the
bipyramid there are two kinds of flip. Flipping a rim edge $r_ir_{i+1}$
replaces it by $H_1H_2$; flipping a hub edge $H_1r_i$ replaces it by
the chord $r_{i-1}r_{i+1}$.

\begin{theorem}\label{thm:rimflip}
Let $e=r_0r_1$ be a rim edge of $T_g$ and $T'$ the result of the flip,
with new edge $e'=H_1H_2$. Then $\Pb(T_g-e)$ has
\[
\frac{g(g+1)(g^2+g+10)}{12}
\]
vertices, and exactly one vertex of $\Pb(T')$ uses $e'$: the perfect
matching consisting of $e'$ and the alternate edges of the rim path.
So $|V(\Pb(T'))|=g(g+1)(g^2+g+10)/12+1$.
\end{theorem}
\begin{proof}
In $T_g-e$ the rim is the path $r_1,r_2,\dots,r_{2g-1},r_0$ of $2g$
vertices. As in the proof of Theorem~\ref{thm:bipyramidvertices}, the
perfect matchings match the hubs to rim vertices at positions $s<t$
along the path such that the three remaining segments are even, that
is, $s$ odd and $t$ even, or the reverse assignment of hubs: $g(g+1)$
in all. A vertex with two odd cycles is given by two disjoint arcs of
the path, of even lengths $a_1,a_2\ge2$, one for each hub, and three
even gaps: with $a_1+a_2=h-2$ and the gaps summing to $2s$,
$s=g+1-h/2$, there are $2\cdot\frac{h-4}2\binom{s+2}2$ of them. Summing,
\[
g(g+1)+\sum_{t=1}^{g-1}t(g-t)(g-t+1)=g(g+1)+\frac{(g-1)g(g+1)(g+2)}{12}
=\frac{g(g+1)(g^2+g+10)}{12}.
\]
In $T'$, a vertex using $e'=H_1H_2$ either matches $e'$, and then the
rim path, which has no other neighbours left, has the unique perfect
matching by alternate edges; or puts $e'$ on an odd cycle
$H_1H_2r_j\dots r_k$ through an arc of $k-j+1$ rim vertices, which is
odd. Then the remaining $2g-(k-j+1)$ rim vertices, an odd number, lie
in at most two subpaths of the rim path, no hub is left, and a path
contains no odd cycle, so they cannot be covered.
\end{proof}

\begin{remark}\label{rem:hubflip}
Hub flips behave differently. For $g=3$, flipping $H_1r_0$, the
common face has $31$ vertices and the new chord $r_5r_1$ is used by
$12$ vertices of the new polytope, two matched and ten on odd cycles,
so it has $43$ vertices against the $42$ of $\Pb(T_3)$; for $g=4$ the
numbers are $88$, $51$ ($3$ matched, $48$ on cycles) and $139$. The
chord closes odd cycles with the rest of the rim, which is why the
argument of Theorem~\ref{thm:rimflip} does not apply. We have no
general formula.
\end{remark}

\section{Genus reduction}\label{sec:reduction}

When two Weierstrass points collide, the hyperelliptic curve
degenerates to a nodal curve whose normalization is hyperelliptic of
genus $g-1$, branched over the other $2g$ points. In terms of the
angle coordinates, a vertex of $\Pb(T)$ with $x_{uv}=1$ is a point
where the edge $uv$ fills the whole cone angle at both ends. This
motivates the following combinatorial operation.

\begin{definition}\label{def:reduction}
An edge $uv$ of $T\in\TT_g$, $g\ge3$, is \emph{reducible} if $u$ and
$v$ have degree $4$ and are joined by no other edge, the triangles at
$uv$ are $uvp$ and $vuq$ with $p\ne q$, and the fourth neighbours $a$
of $u$ and $b$ of $v$ are distinct. The links of $u$ and $v$ are then
the $4$-cycles $v\,p\,a\,q$ and $u\,q\,b\,p$. The \emph{reduction}
$\rho_{uv}T$ deletes $u$, $v$ and their six triangles, which leaves the
quadrilateral hole $p\,a\,q\,b$, and adds the diagonal $ab$; the
inverse operation is the \emph{expansion} of $\rho_{uv}T$ at the edge
$ab$.
\end{definition}

\begin{proposition}\label{prop:reduction}
If $uv$ is reducible, $\rho_{uv}T\in\TT_{g-1}$. For the bipyramid,
$\rho_{r_1r_2}T_g=T_{g-1}$: deleting two adjacent rim vertices and
joining their outer neighbours $r_0r_3$ gives the $(2g-2)$-gonal
bipyramid.
\end{proposition}
\begin{proof}
$\rho_{uv}T$ is a triangulation of the sphere with $2g$ vertices,
$6g-7+1=6(g-1)$ edges and $4g-6+2=4(g-1)$ triangles; the new edge
borders the distinct triangles $abp$ and $abq$, and is not a loop since
$a\ne b$. The other edges keep their triangles. The degrees of $a$ and
$b$ are unchanged and those of $p,q$ drop by $2$; since $p$ is adjacent
to $a,u,v,b$ in $T$, it keeps at least the neighbours $a,b$, and
likewise $q$. For $T_g$, the hubs lose two edges each and the rim
closes up to a $(2g-2)$-cycle.
\end{proof}

Dually, $\rho_{r_1r_2}$ glues two consecutive squares of the prism.

\begin{proposition}\label{prop:prismgluing}
In the $2g$-gonal prism with top cycle $t_0,\dots,t_{2g-1}$, bottom
cycle $b_0,\dots,b_{2g-1}$ and rungs $t_ib_i$, delete $t_1,b_1$ and
identify $t_0$ with $t_2$ and $b_0$ with $b_2$. The result is the
$(2g-2)$-gonal prism, and it is the dual of $\rho_{r_1r_2}T_g$ for the
appropriate labelling.
\end{proposition}
\begin{proof}
Deleting $t_1,b_1$ removes the two cycle edges at each and the rung
$t_1b_1$. The identified vertex $t_0=t_2$ keeps the neighbours
$t_{2g-1}$ and $t_3$ and the rung, now a single edge $t_0b_0=t_2b_2$,
so it has degree $3$; the same holds at the bottom. What remains is two
$(2g-2)$-cycles joined by $2g-2$ rungs. The squares $t_0t_1b_1b_0$ and
$t_1t_2b_2b_1$, dual to two adjacent rim vertices, disappear, and the
two $2g$-gons become $(2g-2)$-gons, as for $\rho_{r_1r_2}T_g$.
\end{proof}

\begin{proposition}\label{prop:redvertices}
If $uv$ is reducible, deleting the component $uv$ is a bijection from
the vertices of $\Pb(T)$ with $x_{uv}=1$ onto the vertices of
$\Pb(\rho_{uv}T)$ with $x_{ab}=0$, that is, of
$\Pb(\rho_{uv}T-ab)=\Pb(T-u-v)$.
\end{proposition}
\begin{proof}
If $uv$ is a single-edge component, the other components avoid $u,v$
and form a subgraph of $T-u-v=\rho_{uv}T-ab$ of the type in
Theorem~\ref{thm:balinski}; conversely, adding $uv$ to such a subgraph
gives one for $T$.
\end{proof}

For $T_g$ this gives $g(g-1)(g^2-g+10)/12$ vertices with $x_{r_1r_2}=1$,
by Theorem~\ref{thm:rimflip} at genus $g-1$; for example $22$ of the
$112$ vertices of $\Pb(T_4)$. The reduction is not confined to the
bipyramids. Flipping the hub edge $H_1r_0$ of $T_4$ creates the chord
$r_7r_1$; in the resulting $T'$ the rim edges $r_2r_3$, $r_3r_4$,
$r_4r_5$, $r_5r_6$ are reducible, while $r_1r_2$ and $r_6r_7$ are not,
since $r_1$ and $r_7$ now have degree $5$; for $r_2r_3$,
Proposition~\ref{prop:redvertices} matches $29$ vertices.

\begin{theorem}\label{thm:lift}
Let $uv$ be a reducible edge of $T\in\TT_g$. If $\rho_{uv}T$ is
realizable, so is $T$.
\end{theorem}
\begin{proof}
Let $y>0$ be a fractional perfect matching of $\rho_{uv}T$ and
$c=y_{ab}$; then $0<c<1$, since $a$ has another edge. The edges
$pa$, $aq$, $qb$, $bp$ of $T$, sides of the triangles $upa$, $uaq$,
$vqb$, $vbp$, are edges of $\rho_{uv}T$. For small $\varepsilon>0$ define
$x$ on $T$ by $x=y$ on the edges of $T-u-v$ except
\[
x_{pa}=y_{pa}-\varepsilon,\quad x_{qa}=y_{qa}-\varepsilon,\quad
x_{pb}=y_{pb}-\varepsilon,\quad x_{qb}=y_{qb}-\varepsilon,
\]
and on the edges at $u,v$ by
\[
x_{ua}=x_{vb}=c+2\varepsilon,\quad x_{up}=x_{uq}=x_{vp}=x_{vq}=\varepsilon,
\quad x_{uv}=1-c-4\varepsilon .
\]
At $a$ the edge $ab$ of weight $c$ is replaced by $ua$ of weight
$c+2\varepsilon$, and $pa$, $qa$ lose $\varepsilon$ each, so the sum is
still $1$; likewise at $b$. At $p$ the new edges $up,vp$ add
$2\varepsilon$ and $pa,pb$ lose $2\varepsilon$; likewise at $q$. At $u$
the sum is $(c+2\varepsilon)+2\varepsilon+(1-c-4\varepsilon)=1$, and
likewise at $v$. For $\varepsilon<\min\{y_{pa},y_{qa},y_{pb},y_{qb},(1-c)/4\}$
all values are positive, so $T$ is realizable by
Theorem~\ref{thm:paper5}.
\end{proof}

The converse fails: among the simple triangulations with $10$ and $12$
vertices there are $10$ and $109$ reducible edges $uv$ with $T$
realizable but $\rho_{uv}T$ not. The expansion at $ab$ is the
composition of two vertex splittings in the sense
of~\cite[Definition~7.1]{Paper5} (split $a$ into $a,u$, then $u$ into
$u,v$), dually two chord insertions; Theorem~\ref{thm:lift} says that
this particular double splitting always lifts realizability, as in the
immersion $C_{g-2}\to C_{g-1}\to C_g$ of~\cite[Corollary~7.12]{Paper5}.

\begin{proposition}\label{prop:commute}
Let $uv$ be reducible in $T$, and let $e$ be an edge neither of whose
triangles contains $u$ or $v$, such that the flips of $e$ in $T$ and in
$\rho_{uv}T$ stay in $\TT_g$ and $\TT_{g-1}$. Then $uv$ is reducible in
the flipped triangulation, with the same $p,q,a,b$, and
$\rho_{uv}(\mathrm{flip}_eT)=\mathrm{flip}_e(\rho_{uv}T)$.
\end{proposition}
\begin{proof}
The triangles of $T$ not containing $u$ or $v$ are triangles of
$\rho_{uv}T$, so $e$ has the same two triangles in both, and the flip
replaces them by the same two triangles on the same four vertices, none
of which is $u$ or $v$. So the flip does not change the stars of $u$
and $v$, and the reduction does not change the triangles at $e$; the
two operations act on disjoint sets of triangles.
\end{proof}

The edges excluded in Proposition~\ref{prop:commute} are the seven
edges at $u$ or $v$ and the four edges $pa,aq,qb,bp$ of their links;
for $T_g$ the proposition applies to the remaining $6g-11$ edges, among
them the rim edges just beyond $a$ and $b$, and for $g=4,\dots,7$ we
checked both orders directly. Among the simple triangulations with
$10$ and $12$ vertices, $112$ of $233$ and $3726$ of $7595$ have a
reducible edge.

\section{Computational verification}\label{sec:verify}

The script \texttt{paper4\_verification.py}~\cite{Code} (Python~3 with
\texttt{numpy} and \texttt{networkx}) recomputes every computational
statement and checks it with an assertion; the full run takes about
five minutes and ends with \texttt{ALL 98 CHECKS PASSED}. It
\begin{itemize}[leftmargin=1.5em]
\item enumerates the vertices of $\Pb(T)$ by Theorem~\ref{thm:balinski}
(and by a memoized count of the patterns $(m,c,h)$), and for small
cases checks the list against a brute-force enumeration of all basic
feasible solutions and checks $A_Tx=\mathbf1$ exactly;
\item generates the simple triangulations with $6$ to $12$ vertices
from a bipyramid by flips~\cite{Wagner1936}, with canonical codes of
the rotation systems, recovering the numbers $2,5,14,50,233,1249,7595$
of~\cite{BowenFisk1967}, and decides the strict Hall condition by
running over all vertex subsets;
\item checks Theorems~\ref{thm:platonic}, \ref{thm:closedform},
\ref{thm:bipyramidvertices}, \ref{thm:census}, \ref{thm:rimflip} and
\ref{thm:lift}, Propositions~\ref{prop:cycles}, \ref{prop:reduction},
\ref{prop:prismgluing}, \ref{prop:redvertices} and \ref{prop:commute},
Examples~\ref{ex:triakis} and~\ref{ex:stacked4}, Remarks~\ref{rem:multi}
and~\ref{rem:hubflip}, and Table~\ref{tab:genus3}, the closed forms
exactly in $\mathbb Q(\sqrt d)$ and numerically for $g\le12$;
\item with the option \texttt{--maps}, reads the $20+862$
triangulations of $\TT_2\cup\TT_3$ from the Lean file
of~\cite{Paper5} and checks Proposition~\ref{prop:tight} and
Remark~\ref{rem:multi} on them.
\end{itemize}

\section{Formal verification}\label{sec:lean}

The file \texttt{Paper4Checks.lean}~\cite{Code} is checked by
Lean~4~\cite{Lean4} (version 4.15.0, core library only) in about one
minute. It proves:
\begin{enumerate}[label=(\roman*)]
\item \texttt{platonic}: for every $g\ge2$, $(g+1)\mid6g$ if and only
if $g\in\{2,5\}$ (the arithmetic of Theorem~\ref{thm:platonic}), for
all $g$;
\item \texttt{octahedron\_length}, \texttt{icosahedron\_length},
\texttt{bipyramid3\_apex}, \texttt{bipyramid3\_base}: the identities
of Proposition~\ref{prop:equilateral} and of
Theorem~\ref{thm:closedform} for $g=3$, as identities in
$\ZZ[\sqrt d]$;
\item \texttt{bipyramid\_counts}, \texttt{bipyramid\_flip}: the counts
of Theorem~\ref{thm:bipyramidvertices} for $2\le g\le8$ and of
Theorem~\ref{thm:rimflip} for $2\le g\le7$, as numbers of spanning
subgraphs of the type in Theorem~\ref{thm:balinski};
\item \texttt{census8}, \texttt{census10}, \texttt{triakis}: statements
(i)--(iii) of Theorem~\ref{thm:census} for $g=3,4$ on the $14$ and
$233$ simple triangulations, and Example~\ref{ex:triakis};
\item \texttt{reduction\_lifts}: for every reducible edge of these
triangulations, if $\rho_{uv}T$ satisfies the strict Hall condition so
does $T$ (instances of Theorem~\ref{thm:lift}).
\end{enumerate}
Items (i) and (ii) are checked by the kernel; (iii)--(v) use
\texttt{native\_decide}, which also trusts the compiler. The
correspondence between spanning subgraphs and vertices
(Theorem~\ref{thm:balinski}), the equivalence of the strict Hall
condition with realizability (Theorem~\ref{thm:paper5}) and the
completeness of the lists of triangulations are not formalized.

\section{Open questions}\label{sec:open}

\begin{enumerate}[label=(\arabic*)]
\item Conjecture~\ref{conj:full}: for simple triangulations, does
realizability imply that every $h$ occurs, equivalently that $T$ has a
spanning subgraph whose components are odd cycles? A proof would need
an odd-cycle analogue of the Tutte--Berge and Las Vergnas deficiency
formulas, or a planar argument.
\item Does every realizable $T\in\TT_g$ have a perfect matching? This
holds for $g\le3$ and for simple triangulations with $g\le5$.
\item Which realizable triangulations have a vertex of $\Pb(T)$ with
more than two odd cycles? For $g=5$ about two thirds do
(Proposition~\ref{prop:cycles}).
\item A formula for the vertices created by a hub flip of the
bipyramid (Remark~\ref{rem:hubflip}), and more generally for the
vertices using the new edge of a flip.
\item The genus-two compactification of~\cite{Paper3} glues the
polytopes along flip faces. Does a genus-$g$ analogue exist, and how
do the reductions of Section~\ref{sec:reduction} fit into its
boundary?
\end{enumerate}

\section*{Code availability}

The script of Section~\ref{sec:verify} and the Lean file of
Section~\ref{sec:lean} are in the folder
\texttt{paper4-\allowbreak higher-\allowbreak genus}
of the repository
\url{https://github.com/armandorodado/weierstrass-delaunay}, archived
at Zenodo~\cite{Code}.

\section*{Tool use}

\emph{Software.} The computations were carried out in Python~3 with
\texttt{numpy} and \texttt{networkx}; the formal proofs were checked
with Lean~4 (version 4.15.0, core library only). The paper was typeset
in \LaTeX{}.

\emph{Artificial intelligence.} The AI assistant Claude (Anthropic)
was used in preparing this paper: to review the draft for mathematical
correctness and consistency with the companion
papers~\cite{Paper1,Paper2,Paper5}; to carry out the exhaustive
computations, write the verification script of
Section~\ref{sec:verify} and the Lean formalization of
Section~\ref{sec:lean}; and to edit the text for language, structure
and \LaTeX{} typesetting. All mathematical content, code and output
were checked by the author, who takes full responsibility for the
paper.


\begin{thebibliography}{99}

\bibitem{Balinski1965}
M.~L.~Balinski, \emph{Integer programming: methods, uses,
computation}, Management Sci. \textbf{12} (1965), 253--313.

\bibitem{BowditchEpstein1988}
B.~H.~Bowditch and D.~B.~A.~Epstein, \emph{Natural triangulations
associated to a surface}, Topology \textbf{27} (1988), 91--117.

\bibitem{BowenFisk1967}
R.~Bowen and S.~Fisk, \emph{Generation of triangulations of the
sphere}, Math. Comp. \textbf{21} (1967), 250--252.

\bibitem{LasVergnas1978}
M.~Las~Vergnas, \emph{An extension of Tutte's $1$-factor theorem},
Discrete Math. \textbf{23} (1978), 241--255.

\bibitem{Lean4}
L.~de~Moura and S.~Ullrich, \emph{The Lean~4 theorem prover and
programming language}, in: Automated Deduction -- CADE 28, Lecture
Notes in Comput. Sci. \textbf{12699}, Springer, 2021, 625--635.

\bibitem{Paper1}
A.~Rodado Amaris, \emph{Delaunay combinatorics of the moduli and
Teichm\"uller space of closed genus-two Riemann surfaces}, preprint,
2026, \href{https://arxiv.org/abs/2611.18684}{arXiv:2611.18684}.

\bibitem{Paper2}
A.~Rodado Amaris, \emph{Circle-pattern linear systems for the twenty
trivalent Delaunay types of a genus-two surface: rank, feasibility and
polytope dimension}, preprint, 2026,
\href{https://arxiv.org/abs/2611.29848}{arXiv:2611.29848}.

\bibitem{Paper3}
A.~Rodado Amaris, \emph{A covering manifold and compactification of
$\MM_2$ via the Delaunay polytope complex}, in preparation.

\bibitem{Paper5}
A.~Rodado Amaris, \emph{Face-constraint independence, a Hall
criterion, and the combinatorial immersion $C_{g-1}\hookrightarrow
C_g$ for hyperelliptic surfaces of arbitrary genus}, preprint, 2026,
\href{https://arxiv.org/abs/2612.02288}{arXiv:2612.02288}.

\bibitem{Code}
A.~Rodado Amaris, \emph{weierstrass-delaunay: code and formal proofs
for the Weierstrass--Delaunay cell decomposition of genus-two and
hyperelliptic moduli spaces}, software, Zenodo, 2026,
\href{https://doi.org/10.5281/zenodo.23870957}{doi:10.5281/zenodo.23870957}.

\bibitem{Thesis}
A.~J.~Rodado Amaris, \emph{Weierstrass Points and Canonical Cell
Decompositions of the Moduli and Teichm\"uller Spaces of Riemann
Surfaces of Genus Two}, Ph.D.\ thesis, University of Melbourne, 2007.
\url{https://minerva-access.unimelb.edu.au/items/db3ae682-386e-51d5-87cb-d755f4d0cb96}

\bibitem{Tutte1947}
W.~T.~Tutte, \emph{The factorization of linear graphs}, J. London
Math. Soc. \textbf{22} (1947), 107--111.

\bibitem{Wagner1936}
K.~Wagner, \emph{Bemerkungen zum Vierfarbenproblem}, Jahresber.
Deutsch. Math.-Verein. \textbf{46} (1936), 26--32.

\end{thebibliography}
\end{document}